\documentclass[11pt,a4paper,reqno]{amsart}
\usepackage[T1]{fontenc}
\usepackage{lmodern,amssymb}
\usepackage[expansion=false]{microtype}
\usepackage[margin=31mm,top=31mm,bottom=31mm,headheight=14pt]{geometry}
\usepackage[shortlabels]{enumitem}
\usepackage[hidelinks]{hyperref}
\hypersetup{pdftitle={Nonreal zeros of the Thue--Morse Dirichlet series},
 pdfauthor={Shuo Li}}
\allowdisplaybreaks[1]
\newtheorem{thm}{Theorem}
\newtheorem{prop}[thm]{Proposition}
\newtheorem{lem}[thm]{Lemma}
\newtheorem{cor}[thm]{Corollary}
\theoremstyle{definition}
\newtheorem{exa}[thm]{Example}
\theoremstyle{remark}

\numberwithin{equation}{section}
\newcommand{\N}{\mathbb N}
\newcommand{\Z}{\mathbb Z}
\newcommand{\Q}{\mathbb Q}
\newcommand{\T}{\mathbb T}
\newcommand{\R}{\mathbb R}
\newcommand{\C}{\mathbb C}
\newcommand{\eps}{\varepsilon}
\newcommand{\dd}{\,\mathrm{d}}
\newcommand{\avg}{\mathcal M}
\newcommand{\gen}[1]{\langle #1\rangle}
\DeclareMathOperator{\Rea}{Re}
\DeclareMathOperator{\Ima}{Im}
\DeclareMathOperator{\Log}{Log}
\title[Zeros of the Thue--Morse Dirichlet series]{Nonreal zeros of the Thue--Morse Dirichlet series}
\author{Shuo Li}
\address{Hangzhou International Innovation Institute of Beihang University,
Sino-French Laboratory for Mathematics, Hangzhou, China}
\email{shuoli@buaa.edu.cn}
\begin{document}

\begin{abstract}
Let $s_2(n)$ be the sum of the binary digits of $n$. Allouche asked whether the series
$F(s)=\sum_{n\ge0}(-1)^{s_2(n)}(n+1)^{-s}$ has zeros outside
the negative integers and the lattice $2\pi i\Z/\log 2$.
We prove that $F$ has at least $cT$ simple zeros in $\Rea s>1$,
$0<\Ima s\le T$, for some $c>0$ and all large $T$.
In the left half-plane we obtain zeros
$\rho_n=-n+z_*+O(2^{-n/q})$ for all sufficiently large integers $n$,
where $\Ima z_*>0$ and $q$ is a positive integer.
The first result follows from a criterion involving correlations of
the coefficients along the primes. The second follows from a criterion
for generating functions satisfying a first-order Mahler equation.

\end{abstract}
\maketitle

\section{Introduction}\label{sec:intro}
For an integer $b\ge2$, let $s_b(n)$ denote the sum of the base-$b$
digits of $n$. The signed Thue--Morse sequence
$\eps_n=(-1)^{s_2(n)}$ satisfies
\begin{equation}\label{eq:rec}
 \eps_0=1,\qquad \eps_{2n}=\eps_n,\qquad \eps_{2n+1}=-\eps_n
\end{equation}
by the binary expansion of $n$ (see also \cite{AS03}).
We consider the Dirichlet series
\begin{equation}\label{eq:F}
 F(s)=\sum_{n\ge0}\frac{\eps_n}{(n+1)^s}
 =1-2^{-s}-3^{-s}+4^{-s}-5^{-s}+\cdots,\qquad \Rea s>1.
\end{equation}
Allouche and Cohen \cite{AC85} proved that $F$ extends to an entire
function and vanishes at the nonpositive integers and at the points
$2\pi i k/\log 2$, $k\in\Z$. Allouche \cite[\S 3.2, p.~381]{AL15}
asked whether these are all its zeros. See also T\'oth \cite{TO22}
for related series. Indeed, splitting
$\widetilde F(s)=\sum_{n\ge1}\eps_n n^{-s}$ into even and odd terms gives
\[
 (1-2^{-s})\widetilde F(s)=-(1+2^{-s})F(s).
\]
This identity continues $\widetilde F$ and shows that the two series
have the same zeros with the same multiplicities off the imaginary axis.

We give two independent negative answers to Allouche's question.
Let $N_{\rm simp}(T)$ count the simple zeros $\rho$ of $F$ with
$\Rea\rho>1$ and $0<\Ima\rho\le T$.

\begin{thm}\label{thm:main}
The function $F$ has the following properties.
\begin{enumerate}[(i)]
\item $\displaystyle\liminf_{T\to\infty}N_{\rm simp}(T)/T>0$.
\item There exist $z_*\in\C$ and an integer $q\ge1$, with
$0\le\Rea z_*<1$ and $\Ima z_*>0$, such that for every sufficiently
large integer $n$ the function $F$ has a zero $\rho_n$ satisfying
\[
 \rho_n=-n+z_*+O(2^{-n/q}).
\]
These zeros are distinct and have positive imaginary parts.
\end{enumerate}
\end{thm}

The zeros in part~(ii) approach a horizontal line as their real parts
tend to $-\infty$. In fact, infinitely many different heights occur
(Corollary~\ref{cor:heights}). 

\subsection{A criterion for simple zeros}
Zeros in the half-plane of absolute convergence have been studied,
for instance, for series with periodic coefficients by Saias and
Weingartner \cite{SW09} and for sums of dilates of $L$-functions by
Pa\'nkowski and Righetti \cite{PR23}. Our criterion uses cancellation
between the coefficients at $p$ and $mp$ for each fixed $m>1$.
Write $p_j$ for the $j$th prime, starting with $p_1=2$.

\begin{thm}[Prime correlation criterion]\label{thm:prime}
Let $a\colon\N\to[-1,1]$ satisfy $a(1)=1$ and $|a(p)|=1$ for all
sufficiently large primes $p$. Suppose that for every integer $m>1$,
\begin{equation*}\tag{C}\label{eq:correlation}
 \lim_{J\to\infty}\frac1{\log J}\sum_{j=1}^J
 \frac{a(p_j)a(mp_j)}{j}=0.
\end{equation*}
Then, for some $c_a>0$ and all sufficiently large $T$, the series
\[
 D_a(s)=\sum_{n\ge1}a(n)n^{-s}
\]
has at least $c_aT$ simple zeros in $\Rea s>1$, $0<\Ima s\le T$.
\end{thm}

Here $\N=\{1,2,\ldots\}$. In particular, a sign sequence on the
odd integers can be extended by zero on the even integers, after
a change of sign if necessary. In this case only odd $m>1$ need
to be checked. Allowing zero coefficients also lets us treat
composite bases in Corollary~\ref{cor:even}.

In Section~\ref{sec:right} we use \eqref{eq:correlation} twice.
First we construct a completely multiplicative function $z_S$ supported
on a finite set $S$ when restricted to the primes. We put
$z_S(p)=-a(p)$ for $p\in S$ and $z_S(p)=0$ otherwise. We add one prime
at a time until
\[
 V_S(1)=\sum_{n\ge1}\frac{a(n)z_S(n)}n<0.
\]
The difficulty is that each choice changes the contribution of all
later primes. We control these changes by an absolutely convergent
series. Since $V_S(\sigma)\to1$ as $\sigma\to+\infty$, $V_S$ has a
real zero greater than~$1$.

A vertical translation multiplies each prime coefficient by a
number of modulus one. We therefore pass from $z_S$ to a completely
multiplicative function $\epsilon$ with values in
$\T=\{z\in\C:|z|=1\}$. The maximum modulus principle gives such a
function for which $\sum a(n)\epsilon(n)n^{-s}$ has a zero in
$\Rea s>1$. Our argument is related to the density lemma of
Gl\"ockner and Lucht \cite{GL14}. We use \eqref{eq:correlation} again
to split a multiple zero by changing a single prime phase.
Kronecker's theorem and Rouch\'e's theorem then give the stated
lower bound for the number of simple zeros of $D_a$.

\subsection{A criterion for nonreal zeros}
For a bounded complex sequence $(a_n)_{n\ge0}$, not identically zero, put
\[
 A(z)=\sum_{n\ge0}a_n z^n\quad (|z|<1),\qquad
 F_a(s)=\sum_{n\ge0}\frac{a_n}{(n+1)^s}\quad(\Rea s>1).
\]

\begin{thm}[Mahler equation criterion]\label{thm:mahler}
Let $b\ge2$ be an integer. Suppose that a rational function $R$
has a zero of order $d\ge1$ at $1$ and satisfies
\begin{equation*}\tag{M}\label{eq:mahler}
 A(z)=R(z)A(z^b)\qquad(|z|<1).
\end{equation*}
For $R=U/V$ in lowest terms, this means that
$V(z)A(z)=U(z)A(z^b)$ throughout the open unit disk.

Then $F_a$ extends to an entire function. There exist a nonreal number
$z_*$ with $0\le\Rea z_*<d$ and an integer $q\ge1$ such that, for every
sufficiently large integer $n$, $F_a$ has a zero
\begin{equation}\label{eq:mahlerzeros}
 \rho_n=-dn+z_*+O(b^{-n/q}).
\end{equation}
These zeros are pairwise distinct and lie in $\Rea s<0$. If the coefficients
are real, we may choose $\Ima z_*>0$.
\end{thm}

\begin{exa}\label{exa:rational}
The factor $R$ may have poles in the unit disk.
Let $T(z)=\sum_{n\ge0}\eps_nz^n$ and $A(z)=(1-2z)T(z)$.
The coefficients $a_0=1$ and $a_n=\eps_n-2\eps_{n-1}$ for $n\ge1$
form a $2$-automatic sequence by closure under shifts and termwise
linear combinations \cite{AS03}. Since $T(z)=(1-z)T(z^2)$, we have
\[
 R(z)=\frac{(1-2z)(1-z)}{1-2z^2}.
\]
The zeros of $A(z^2)=(1-2z^2)T(z^2)$ cancel the poles at
$\pm1/\sqrt{2}$. Thus Theorem~\ref{thm:mahler} applies with $d=1$.
\end{exa}

Grabner \cite{GR93} and Allouche, Mend\`es France and Peyri\`ere
\cite{AMP00} studied analytic continuation by Mellin transforms.
Radial asymptotics for Mahler functions were studied by Coons
\cite{CO20} and Poulet and Rivoal \cite{PR24}.
For the Thue--Morse sequence the function $W$ used in Section~\ref{sec:left}
already occurs in Berg and Kr\"uppel \cite[Prop.~9.3]{BK98}, together
with its decomposition into a Gaussian factor and a periodic function
in the logarithmic variable.

We use this structure to locate zeros. We shift $\Gamma(s)F_a(s)$ by $-dn$, normalize the resulting functions, and prove convergence to an entire
function $J$ with error $O_K(b^{-n})$ on each compact set $K$.
After multiplication by a nonvanishing exponential, $J$ becomes
periodic. Fourier inversion and the decay of $e^{-x}A(e^{-x})$ at
zero rule out a trigonometric polynomial. Hadamard's factorization
theorem then forces infinitely many nonreal zeros in one period.
Rouch\'e's theorem transfers these zeros to $F_a$.

\subsection{Even bases}
The two criteria apply to the same family. Write
\[
 t_b(n)=(-1)^{s_b(n)},\qquad
 F_b(s)=\sum_{n\ge0}\frac{t_b(n)}{(n+1)^s}.
\]
Thus $t_2(n)=\eps_n$ and $F_2=F$.

\begin{cor}\label{cor:even}
For every even integer $b\ge2$, both parts of Theorem~\ref{thm:main} hold for
$F_b$ with $b^{-n/q}$ in place of $2^{-n/q}$. The constants, $z_*$ and $q$ may depend on $b$.
\end{cor}
The parity condition has a simple explanation. If $b$ is odd, then
$s_b(n)\equiv n\pmod2$ and $F_b(s)=(1-2^{1-s})\zeta(s)$.
In particular $F_b$ has no zeros in $\Rea s>1$.

\section{Simple zeros in the half-plane of absolute convergence}
\label{sec:right}

\subsection{Vertical translates}
For a completely multiplicative function $\epsilon\colon\N\to\T$, put
\[
 D_{a,\epsilon}(s)=\sum_{n\ge1}\frac{a(n)\epsilon(n)}{n^s}
 \qquad(\Rea s>1).
\]
We first recall the passage from one zero of a twist to many zeros
of $D_a$. We give the argument to keep track of simplicity and the
spacing of the translates. For the general theory of almost periodic
functions, see Jessen and Tornehave \cite{JT45}.

\begin{lem}\label{lem:transfer}
Let $|a(n)|\le1$ and $a(1)=1$. If $D_{a,\epsilon}$ has a zero $s_*$ in
$\Rea s>1$, then $D_a$ has at least $cT$ distinct zeros in
$\Rea s>1$, $0<\Ima s\le T$, for some $c>0$ and all large $T$.
If $s_*$ is simple, these zeros can be chosen simple.
\end{lem}

\begin{proof}
Take a closed disk $K$ of radius $r$ about $s_*$ in $\Rea s>1$
containing no other zero of $D_{a,\epsilon}$. Such a disk exists since
$D_{a,\epsilon}(\sigma)\to1$ as $\sigma\to+\infty$.
Put $\eta=\min_{\partial K}|D_{a,\epsilon}|>0$.
By Rouch\'e's theorem, $D_a$ has as many zeros in $K+it$ as
$D_{a,\epsilon}$ has in $K$, counted with multiplicity, whenever
\begin{equation}\label{eq:approx}
 \sup_{s\in K}|D_a(s+it)-D_{a,\epsilon}(s)|<\eta .
\end{equation}
Put $\sigma_0=\min_{s\in K}\Rea s$. Choose $N$ so that $2\sum_{n>N} n^{-\sigma_0}<\eta/2$.
For $n\le N$, telescoping the prime factors gives
\[
 |n^{-it}-\epsilon(n)|
 \le\sum_{p\le N}v_p(n)|p^{-it}-\epsilon(p)|,
\]
where $v_p(n)$ is the exponent of $p$ in $n$.
Thus \eqref{eq:approx} holds whenever
$\Phi(t)=(p^{-it})_{p\le N}$ belongs to a sufficiently small open
neighborhood $U$ of $(\epsilon(p))_{p\le N}$ in the finite torus.

The numbers $\log p$ are linearly independent over $\Q$ by unique
factorization. Kronecker's theorem gives density of $\Phi(\R)$.
The translates $\Phi(-u)U$, $u\in\R$, therefore cover the torus.
Choose a finite subcover and let $u_-$ and $u_+$ be the least and
greatest parameters in it. For every real $H$, some parameter $u$ in this subcover satisfies
$\Phi(H-u_-)\in\Phi(-u)U$. Thus $t=H-u_-+u$ satisfies
\eqref{eq:approx} and belongs to $[H,H+u_+-u_-]$.
Choose $L>\max\{2r,u_+-u_-\}$ and take one such $t_j$ in
$[2jL,(2j+1)L]$ for each $j\ge1$. Then
$2r<t_{j+1}-t_j\le3L$. The disks $K+it_j$ are disjoint, and
at least $T/(2L)-O(1)$ of them lie in $0<\Ima s\le T$.
This proves both claims.
\end{proof}

\subsection{Choosing the primes}
We now assume the hypotheses of Theorem~\ref{thm:prime}. For a bounded
function $f$ on the primes, write
\[
 \avg(f)=\lim_{J\to\infty}\frac1{\log J}
             \sum_{j=1}^J\frac{f(p_j)}j
\]
when the limit exists.

\begin{lem}\label{lem:mean}
If $\sum_{m\ge1}|c_m|<\infty$ and
$f(p)=\sum_{m\ge1}c_m a(p)a(pm)$, then $\avg(f)=c_1$.
If $f$ is real and $c_1=1$, then for every $0<\alpha<1$,
\begin{equation}\label{eq:many}
 \sum_{p:\,f(p)\ge\alpha}\frac1p=\infty .
\end{equation}
\end{lem}

\begin{proof}
The term $m=1$ has mean $c_1$ since $a(p)^2=1$ for all sufficiently
large $p$. The other terms have mean zero by \eqref{eq:correlation}.
The normalized harmonic sums are bounded for $J\ge2$, so dominated
convergence allows termwise averaging.

For the second claim put $E=\{j:f(p_j)\ge\alpha\}$. If
$\sum_{j\in E}1/p_j<\infty$, then
\[
 \frac1{\log J}\sum_{\substack{j\le J\\j\in E}}\frac{f(p_j)}j
 \longrightarrow0.
\]
Indeed, $p_j\ll j\log j$ for $j\ge2$ by the prime number theorem.
For $2\le j\le J$ each summand, including the normalization, is
$O(1/p_j)$ and tends to zero for fixed $j$. The term $j=1$ is
negligible. The complementary sum has upper limit at most $\alpha$,
contrary to $\avg(f)=1$.
\end{proof}

For a set $S$ of primes with $|a(p)|=1$ on $S$, put
\[
 \gen S=\{n\in\N:\forall p\text{ prime},\ p\mid n\Rightarrow p\in S\},\qquad
 z_S(p)=
 \begin{cases}
  -a(p), &p\in S,\\
  0, &p\notin S.
 \end{cases}
\]
Extend $z_S$ completely multiplicatively with $z_S(1)=1$.
For finite $S$ define
\[
 V_S(s)=\sum_{n\in\gen S}\frac{a(n)z_S(n)}{n^s},\qquad
 M_S=\sum_{n\in\gen S}\frac1n=\prod_{p\in S}(1-p^{-1})^{-1}.
\]
The finite Euler product for $\sum_{n\in\gen S}n^{-\sigma}$
shows that $V_S$ converges absolutely for $\sigma=\Rea s>0$.
In particular, $V_\varnothing(1)=1$ and
\[
 V_S(1)=1-\sum_{p\in S}\frac1p+
 \sum_{\substack{n\in\gen S\\n\ {\rm composite}}}
       \frac{a(n)z_S(n)}n.
\]
When we add a prime $p$, we must control the new composite terms as
well as the term $-1/p$.

\begin{prop}\label{prop:negative}
There is a finite set $S$ of primes with $|a(p)|=1$ on $S$ and $V_S(1)<0$.
\end{prop}

\begin{proof}
Put
\[
 b_S(p)=\sum_{m\in\gen S}\frac{z_S(m)}m a(p)a(pm).
\]
For $p\notin S$ with $|a(p)|=1$, write each new integer as $p^k m$
with $k\ge1$, $m\in\gen S$. Terms with $k=1$ contribute
$-b_S(p)/p$, while those with $k\ge2$ contribute at most
$M_S\sum_{k\ge2}p^{-k}$ in absolute value. Hence
\begin{equation}\label{eq:decrease}
 V_{S\cup\{p\}}(1)\le V_S(1)-\frac{b_S(p)}p+\frac{M_S}{p(p-1)}.
\end{equation}

Start with $S=\varnothing$. Consider in increasing order all primes
$p>4e^8+1$ with $|a(p)|=1$. Add $p$ precisely when $b_S(p)\ge1/2$,
and stop as soon as $\sum_{p\in S}1/p>4$. Before each decision,
\[
 \log M_S\le 2\sum_{p\in S}\frac1p\le8.
\]
Thus each addition decreases $V_S(1)$ by at least $1/(4p)$
by \eqref{eq:decrease}. If the process stops, then
$V_S(1)\le1-\frac14\sum_{p\in S}1/p<0$.

It remains to prove termination. Suppose the process continues
indefinitely. Let $S_j$ be the set after $j$ decisions and let
$S_\infty=\bigcup_j S_j$. Every integer has only finitely many prime
factors, so $\gen{S_j}$ increases to $\gen{S_\infty}$. Consequently
\[
 M_{S_\infty}:=\sum_{m\in\gen{S_\infty}}\frac1m
 =\lim_{j\to\infty}M_{S_j}\le e^8.
\]
We can now use the fixed function $b_{S_\infty}$, defined by the
same absolutely convergent series as $b_S$. Since the weights agree
on $\gen{S_j}$,
\[
 \sup_p|b_{S_\infty}(p)-b_{S_j}(p)|
 \le M_{S_\infty}-M_{S_j}\longrightarrow0.
\]
Lemma~\ref{lem:mean} with $c_m=z_{S_\infty}(m)/m$ shows that the
primes with $b_{S_\infty}(p)\ge3/4$ have divergent reciprocal sum.
For all large $j$ the displayed supremum is less than $1/4$.
Hence whenever the next prime $p$ satisfies $b_{S_\infty}(p)\ge3/4$,
we have $b_{S_j}(p)>1/2$. All sufficiently large such primes are selected. This contradicts $\sum_{p\in S_\infty}1/p\le4$.
\end{proof}

\subsection{From a negative value to a unimodular twist}
The following argument is a direct version of the passage from the
polydisk to prime phases in the theory of Dirichlet series. Compare
the density lemma and its proof for free semigroups in
Gl\"ockner and Lucht \cite{GL14}. We include the argument because
we need a twist with an exact zero.

\begin{prop}\label{prop:twistzero}
If $V_S(1)<0$ for some finite $S$, there exist $\beta>1$ and a
completely multiplicative $\epsilon\colon\N\to\T$ such that
$D_{a,\epsilon}(\beta)=0$.
\end{prop}

\begin{proof}
For $\sigma>1$ and $w=(w_p)_p$ with $|w_p|\le1$ put
\[
 Q(\sigma,w)=\sum_{n\ge1}\frac{a(n)}{n^\sigma}
                 \prod_{p\mid n}w_p^{v_p(n)},\qquad
 m(\sigma)=\min_{|w_p|\le1}|Q(\sigma,w)|,\quad
 m_1(\sigma)=\min_{|w_p|=1}|Q(\sigma,w)|.
\]
The restrictions hold for every prime. Both products of coordinate
sets are compact in the product topology. The series converges
uniformly for $\sigma\ge\sigma_0>1$ and all such $w$. Its terms depend
on finitely many coordinates. Thus $Q$ is continuous, the minima are
attained, and both minimum functions are continuous in $\sigma$.

Taking $w_p=z_S(p)$ gives $Q(\sigma,w)=V_S(\sigma)$. This real
function is negative near $1$ and tends to $1$ as $\sigma\to+\infty$.
Hence $m$ has a zero. Since $|Q(\sigma,w)-1|\le\sum_{n\ge2}n^{-2}<1$
for $\sigma\ge2$, $m$ has a largest zero $\beta>1$.

Fix $\sigma>\beta$. Then $Q(\sigma,w)$ never vanishes on the closed
polydisk. Starting at a minimizer, vary just the first coordinate.
The reciprocal $1/Q$ is continuous on the closed disk in that
coordinate and holomorphic in its interior. The maximum modulus
principle lets us move the coordinate to the unit circle without
increasing $|Q|$, hence without changing its minimum. Repeat for the
other primes in order. The minimizers converge coordinatewise to a
point on the product of the unit circles, so $m_1(\sigma)=m(\sigma)$.
The choice of the largest zero permits this argument for every
$\sigma>\beta$. By continuity,
\[
 m_1(\beta)=\lim_{\sigma\to\beta^+}m(\sigma)=0.
\]
Extending the minimizing prime phases completely multiplicatively
gives the required $\epsilon$.
\end{proof}

\subsection{Changing one prime phase}
The second use of \eqref{eq:correlation} ensures that a multiple zero
can be split by a change at a single prime.

\begin{prop}\label{prop:simple}
Suppose $D_{a,\epsilon}(s_0)=0$ with $\Rea s_0>1$. Every neighborhood
of $s_0$ contains a simple zero of a twist obtained by changing
$\epsilon$ on at most one prime.
\end{prop}

\begin{proof}
For a prime $p$, put
\[
 B_p(s)=\sum_{n\ge1}\frac{v_p(n)a(n)\epsilon(n)}{n^s}.
\]
If we multiply $\epsilon(p)$ by $e^{i\theta}$ and keep all other
prime phases fixed, the new twist $D_\theta$ satisfies
\begin{equation}\label{eq:change}
 D_\theta(s)=D_{a,\epsilon}(s)+i\theta B_p(s)+O(\theta^2)
 \qquad(\theta\to0,\ \theta\in\R).
\end{equation}
Indeed, the $n$th coefficient is multiplied by $e^{i\theta v_p(n)}$.
The estimate $|e^{ix}-1-ix|\le x^2/2$ for real $x$ and the bound
$v_p(n)\le\log n/\log 2$ give uniformity on compact subsets of
$\Rea s>1$.

We show that $B_p(s_0)\ne0$ for infinitely many primes. Writing
$n=pm$ and using $v_p(pm)=1+v_p(m)$ gives
\[
 \frac{a(p)p^{s_0}}{\epsilon(p)}B_p(s_0)
 =\sum_{m\ge1}\frac{\epsilon(m)}{m^{s_0}}a(p)a(pm)+R_p,\qquad
 |R_p|\le\frac1{\log p}\sum_{m\ge1}\frac{\log m}{m^{\Rea s_0}}.
\]
The series over $m$ has mean $1$ by
Lemma~\ref{lem:mean}, and $R_p\to0$. Thus the left-hand side has
mean $1$ and cannot vanish for all sufficiently large primes.

If the zero is multiple, let $k\ge2$ be its multiplicity and choose
$p$ with $B_p(s_0)\ne0$. Write
$D_{a,\epsilon}(s_0+w)=Aw^k+O(w^{k+1})$ with $A\ne0$.
Setting $\theta=h^k$ and $w=hz$ in \eqref{eq:change} yields
\[
 h^{-k}D_{h^k}(s_0+hz)\longrightarrow Az^k+iB_p(s_0)
 \qquad(h\to0^+)
\]
locally uniformly in $z$. The polynomial on the right has $k$
distinct roots. On small disjoint circles around them, Rouch\'e's
theorem gives one zero inside each circle, counted with multiplicity,
for all sufficiently small $h>0$. These zeros are simple and in the
original variable they tend to $s_0$.
\end{proof}

\begin{proof}[Proof of Theorem~\ref{thm:prime}]
Propositions~\ref{prop:negative} and~\ref{prop:twistzero} give
a zero of a unimodular twist in $\Rea s>1$.
By Proposition~\ref{prop:simple} a twist has a simple zero in the
same half-plane. Lemma~\ref{lem:transfer} now gives the result.
\end{proof}

\subsection{Application to digit sums in even bases}
Fix an even integer $b\ge2$ and remove the multiples of $b$ by setting
\[
 a(n)=
 \begin{cases}
  t_b(n-1),& b\nmid n,\\
  0,& b\mid n.
 \end{cases}
\]
The last digit of $bn-1=b(n-1)+(b-1)$ is odd, so
$t_b(bn-1)=-t_b(n-1)$. Thus
\begin{equation}\label{eq:odd}
 D_a(s)=F_b(s)-\sum_{n\ge1}\frac{t_b(bn-1)}{(bn)^s}
       =(1+b^{-s})F_b(s).
\end{equation}
For $b=2$, this is just the series over the odd denominators.
For composite $b$, the condition $b\nmid n$ need not define a
multiplicatively closed set. This is why Theorem~\ref{thm:prime}
allows zero coefficients.

\begin{lem}\label{lem:primecorr}
For every integer $m>1$ we have
\[
 \lim_{J\to\infty}\frac1J\sum_{j=1}^J a(p_j)a(mp_j)=0.
\]
\end{lem}

\begin{proof}
If $b\mid m$, every summand vanishes. Otherwise, for every prime
$p\nmid b$, neither $p$ nor $mp$ is divisible by $b$.
Subtracting one from either integer decreases its digit sum by one.
Hence $a(p)a(mp)=f(p)$, where $f(n)=t_b(n)t_b(mn)$.

Fix a residue class $r\bmod D$. In Dartyge and Tenenbaum
\cite[Cor.~2.10, Eq.~(2.26)]{DT05}, take base $b$, multipliers
$1,m$ and both moduli equal to $2$. The multipliers are distinct
and neither is divisible by $b$. Since $\gcd(2,b-1)=1$, both
$m_j^*$ in their notation equal $1$. Their congruences reduce to
$n\equiv r\pmod D$, so $\Delta=D$. For each $(u,v)\in\{0,1\}^2$
we obtain
\[
 \#\{n\le x:n\equiv r\pmod D,\
   (s_b(n),s_b(mn))\equiv(u,v)\pmod2\}
 =\frac{x}{D}\cdot\frac12\cdot\frac12+o(x).
\]
Two pairs give each sign of $f$. Thus each sign has relative
density $1/2$ among the integers coprime to any fixed $Q$.

The sequence $f$ is $b$-automatic by closure under arithmetic
subsequences and termwise products \cite{AS03}. By Adamczewski,
Drmota and M\"ullner \cite[Thm.~1.4 and Rem.~1.5]{ADM22}, for
a suitable $Q$ the same densities hold along the primes. Omitting
the finitely many prime divisors of $b$ does not affect the limit.
\end{proof}

\begin{proof}[Proof of Theorem~\ref{thm:main}(i) and the first part of
Corollary~\ref{cor:even}]
Let $U(J)=\sum_{j\le J}a(p_j)a(mp_j)$ for fixed $m>1$.
Lemma~\ref{lem:primecorr} gives $U(J)=o(J)$, so partial summation yields
\[
 \sum_{j\le J}\frac{a(p_j)a(mp_j)}j
 =\frac{U(J)}J+\sum_{j<J}\frac{U(j)}{j(j+1)}=o(\log J).
\]
This proves \eqref{eq:correlation}. Since $a(1)=1$ and $|a(p)|=1$
for $p\nmid b$, the conclusion follows from Theorem~\ref{thm:prime}
and \eqref{eq:odd}. The factor $1+b^{-s}$ has no zeros in $\Rea s>1$.
\end{proof}

\section{Nonreal zeros in the left half-plane}\label{sec:left}
Throughout this section we assume the hypotheses of
Theorem~\ref{thm:mahler}. Products in meromorphic identities
are evaluated at removable singularities by continuity.

\subsection{The Mellin integral and its translates}
\label{sub:mellin}

For $\Rea z>0$, let
\[
 h(z)=e^{-z}A(e^{-z})
     =\sum_{n\geq 0}a_ne^{-(n+1)z}.
\]
The function $h$ is holomorphic and has period $2\pi i$.

By \eqref{eq:mahler}, we have
\[
 h(z)=e^{(b-1)z}R(e^{-z})h(bz).
\]
Since $R$ has a zero of order $d$ at $1$ and
$1-e^{-z}$ has a simple zero at $0$, we can write
\begin{equation}\label{eq:hscale}
 e^{(b-1)z}R(e^{-z})=cz^du(z),
 \qquad
 h(z)=cz^du(z)h(bz),
\end{equation}
where $c\neq 0$ and $u$ is meromorphic on $\C$,
holomorphic at $0$, and satisfies $u(0)=1$.

Since $(a_n)_{n\geq 0}$ is bounded, we have
\[
 |h(x)|\leq\frac{\sup_n|a_n|}{e^x-1}
 \qquad(x>0).
\]
In particular, $h(x)=O(x^{-1})$ as $x\to 0^+$.
By induction on $k$, it follows from \eqref{eq:hscale}
that
\[
 h(x)=O_k(x^{kd-1})
 \qquad(x\to 0^+)
\]
for every integer $k\geq 1$.
Since $d\geq 1$, we obtain
\begin{equation}\label{eq:flat}
 h(x)=O_N(x^N)\quad(x\to 0^+),\qquad
 h(x)=O(e^{-x})\quad(x\to+\infty)
\end{equation}
for every integer $N\geq 1$.

The bounds in \eqref{eq:flat} imply that the Mellin transform
\begin{equation}\label{eq:I}
 I(s)=\int_0^\infty x^{s-1}h(x)\dd x
\end{equation}
converges absolutely and locally uniformly in $\C$, so $I$ is entire.
Termwise integration gives $I(s)=\Gamma(s)F_a(s)$ for $\Rea s>1$
(see \cite[Lemmas~1 and~2]{FGD95}). Since $1/\Gamma$ is entire
and has only real zeros, $I/\Gamma$ extends $F_a$ to an entire
function with the same nonreal zeros as $I$, including multiplicities.

We now explain the shift by $dn$ in \eqref{eq:mahlerzeros}.
Applying \eqref{eq:hscale} in the other direction, we get
\begin{equation}\label{eq:iterate}
 h(b^{-n}x)=c^nb^{-dn(n+1)/2}x^{dn}h(x)
              \prod_{j=1}^n u(b^{-j}x).
\end{equation}
The factor $x^{dn}$ cancels $x^{-dn}$ after the change of
variable in
\[
 I(s-dn)=b^{-n(s-dn)}\int_0^\infty x^{s-dn-1}h(b^{-n}x)\dd x.
\]
This leads us to define
\begin{equation}\label{eq:In}
 I_n(s)=c^{-n}b^{ns-dn(n-1)/2}I(s-dn).
\end{equation}
Equations \eqref{eq:iterate} and \eqref{eq:In} give
\[
 I_n(s)=\int_0^\infty x^{s-1}W_n(x)\dd x,
\]
where
\begin{equation}\label{eq:Wn}
 W_n(x)=c^{-n}b^{dn(n+1)/2}x^{-dn}h(b^{-n}x)
       =h(x)\prod_{j=1}^n u(b^{-j}x).
\end{equation}
The expression involving $h(b^{-n}x)$ defines $W_n(x)$ even when
one of the factors in the finite product has a pole.

\subsection{The limiting Mellin transform}\label{sub:limit}

We now study the limit of $I_n(s)$ as $n\to\infty$.
In view of \eqref{eq:Wn}, we define
\[
 B(z)=\prod_{j\geq 1}u(b^{-j}z),
 \qquad
 W(z)=h(z)B(z)\quad(\Rea z>0).
\]
Since $u(z)=1+O(z)$ at $0$, the tail of the product converges
uniformly on each fixed disk to a nonvanishing holomorphic function
once sufficiently many initial factors are omitted. Thus $B$ is
meromorphic on $\C$ and $B(0)=1$.

The purpose of introducing $B$ is to remove the factor
$u(z)$ from \eqref{eq:hscale}. Indeed, by definition,
\[
 B(bz)=u(z)B(z).
\]
It follows from \eqref{eq:hscale} that
\begin{equation}\label{eq:Wshift}
\begin{aligned}
 W(bz)
 &=h(bz)B(bz)\\
 &=h(bz)u(z)B(z)\\
 &=c^{-1}z^{-d}W(z).
\end{aligned}
\end{equation}

Since $B$ is holomorphic at $0$, $W$ is holomorphic
for $\Rea z>0$ and $|z|$ sufficiently small.
For any $z$ with $\Rea z>0$, we can choose an integer
$k$ large enough so that $b^{-k}z$ lies in this region.
Applying \eqref{eq:Wshift} $k$ times shows that $W$
is holomorphic on the whole right half-plane.
Moreover, $W\not\equiv 0$ since $h\not\equiv 0$ and
$B(0)=1$.

We next study the growth of $W(x)$ as $x\to 0^+$
and as $x\to+\infty$.
Put $\ell=\log b$ and choose $\lambda\in\C$ such that
$e^\lambda=c$.
Taking $z=e^v$ in \eqref{eq:Wshift}, we obtain
\[
 W(e^{v+\ell})=e^{-dv-\lambda}W(e^v)
 \qquad(v\in\R).
\]
We seek a nonvanishing function $g$ satisfying the same equation.
For $g(v)=\exp(\alpha v^2+\beta v)$ the ratio $g(v+\ell)/g(v)$
equals $\exp(2\alpha\ell v+\alpha\ell^2+\beta\ell)$.
Matching coefficients gives $2\alpha\ell=-d$ and
$\alpha\ell^2+\beta\ell=-\lambda$. Hence we take
\[
 g(v)=\exp\left(-\frac{d}{2\ell}v^2+
               \left(\frac d2-\frac{\lambda}{\ell}\right)v\right),
 \qquad P(v)=\frac{W(e^v)}{g(v)}.
\]
Both the numerator and the denominator of $P$ acquire the factor
$e^{-dv-\lambda}$ when $v$ is replaced by $v+\ell$.
Thus $P$ is continuous and periodic, and hence bounded.
We have proved that
\begin{equation}\label{eq:profile}
 W(e^v)=g(v)P(v),\qquad P(v+\ell)=P(v).
\end{equation}

The negative quadratic term implies that
$e^{M|v|}W(e^v)$ is integrable for every $M>0$.

\begin{prop}\label{prop:mellinlimit}
The function
\[
 J(s)=\int_0^\infty x^{s-1}W(x)\dd x
     =\int_{\R}e^{sv}W(e^v)\dd v
\]
is entire and not identically zero. Moreover, it satisfies
\begin{equation}\label{eq:Jshift}
 J(s+d)=c^{-1}b^{s+d}J(s).
\end{equation}
For every compact set $K\subset\C$,
\begin{equation}\label{eq:rate}
 \sup_{s\in K}|I_n(s)-J(s)|=O_K(b^{-n}).
\end{equation}
\end{prop}

\begin{proof}
For $|\Rea s|\le M$, \eqref{eq:profile} gives
\[
 |e^{sv}W(e^v)|
 \le \|P\|_\infty\exp\left(-\frac{d}{2\ell}v^2+C_M|v|\right),
 \qquad C_M=M+\left|\frac d2-\frac{\Rea\lambda}{\ell}\right|.
\]
The bound is integrable, so $J$ is entire. If $J(it)=0$ for every
real $t$, uniqueness of the Fourier transform applied to the continuous
integrable function $v\mapsto W(e^v)$ gives $W(x)=0$ for every $x>0$.
The identity theorem then contradicts $W\not\equiv0$.
Substituting $x=by$ in $J(s+d)$ and using \eqref{eq:Wshift} gives
\[
 J(s+d)=b^{s+d}\int_0^\infty y^{s+d-1}W(by)\dd y
       =c^{-1}b^{s+d}J(s).
\]

Finally, to prove \eqref{eq:rate}, we only need to divide by $B$ near $0$.
Choose $\delta>0$ so that $B$ is holomorphic and nonzero on
$|z|\le\delta$. Since $B(0)=1$, there is a constant $C$ such that
\[
 \left|B(y)^{-1}-1\right|\le Cy\qquad(0\le y\le\delta).
\]
Put $X_n=\delta b^n$ and write $\sigma=\Rea s$.
Splitting the product for $B$ after $n$ factors gives
$W(x)=W_n(x)B(b^{-n}x)$ as a meromorphic identity. In particular,
$W_n(x)=W(x)/B(b^{-n}x)$ for $0<x\le X_n$, even if individual
factors in \eqref{eq:Wn} have poles. Hence
\[
 \int_0^{X_n}x^{\sigma-1}|W_n(x)-W(x)|\dd x
 \le Cb^{-n}\int_0^\infty x^\sigma|W(x)|\dd x=O_K(b^{-n}).
\]
For the tail of $J$, we use $x^{-1}\le X_n^{-1}$ to get
\[
 \int_{X_n}^\infty x^{\sigma-1}|W(x)|\dd x
 \le X_n^{-1}\int_0^\infty x^\sigma |W(x)|\dd x=O_K(b^{-n}).
\]

For the tail of $I_n$, use the expression for $W_n$ in terms of
$h$ in \eqref{eq:Wn} and put $y=b^{-n}x$. We obtain
\[
\begin{aligned}
 \int_{X_n}^\infty x^{\sigma-1}|W_n(x)|\dd x
 &= |c|^{-n}b^{n\sigma-dn(n-1)/2}
    \int_\delta^\infty y^{\sigma-dn-1}|h(y)|\dd y\\
 &\le |c|^{-n}b^{n\sigma-dn(n-1)/2}\delta^{-dn}
    \int_\delta^\infty y^{\sigma-1}|h(y)|\dd y.
\end{aligned}
\]
The last integral is bounded uniformly for $s\in K$ by
\eqref{eq:flat}. The other factors have product at most
$b^{-dn^2/2+C_Kn}$ for some $C_K$. Adding the three bounds
proves \eqref{eq:rate}.
\end{proof}

\subsection{Nonreal zeros of the limit}\label{sub:nonreal}

We turn $J$ into a periodic entire function $H$ of finite order
with the same zeros. If $H$ had only finitely many zeros in one
period, Hadamard's factorization theorem would make $H$ a
trigonometric polynomial. We first rule out this possibility
by Fourier inversion and the periodicity of $h$.

Let
\begin{equation}\label{eq:H}
 H(s)=\exp\left(
 -\frac{\ell}{2d}s(s+d)+\frac{\lambda}{d}s
 \right)J(s).
\end{equation}
By \eqref{eq:Jshift}, we have
\[
 H(s+d)=H(s).
\]
Moreover, $H$ is entire and has the same zeros as $J$,
with the same multiplicities.

We first give an upper bound for $|H(s)|$.
For $s=\sigma+it$ with $0\leq\sigma\leq d$, we have
\[
\begin{aligned}
 |J(s)|
 &\leq\int_0^\infty x^{\sigma-1}|W(x)|\dd x\\
 &\leq\int_0^1 x^{-1}|W(x)|\dd x
 +\int_1^\infty x^{d-1}|W(x)|\dd x.
\end{aligned}
\]
Both integrals converge by \eqref{eq:profile}.
Hence $J$ is bounded in $0\leq\Rea s\leq d$.
By \eqref{eq:H} and the periodicity of $H$, there exist
two positive constants $C$ and $C'$ such that
\begin{equation}\label{eq:Hbound}
 |H(\sigma+it)|\leq C\exp(C't^2)
 \qquad(\sigma,t\in\R).
\end{equation}
In particular, $H$ is an entire function of order at
most two.

Recall that a trigonometric polynomial of period $d$
is a function of the form
\[
 \sum_{k=-N}^{N}u_k e^{2\pi iks/d},
\]
where $N$ is a nonnegative integer and $u_k\in\C$.

\begin{lem}\label{lem:nottrig}
The function $H$ is not a trigonometric polynomial.
\end{lem}

\begin{proof}
Suppose that
\[
 H(s)=\sum_{k=-N}^{N}u_k e^{2\pi iks/d}.
\]
Then
\[
 |H(it)|
 \leq\sum_{k=-N}^{N}|u_k|e^{-2\pi kt/d}
 \leq Ce^{2\pi N|t|/d}
\]
for some constant $C>0$.

By \eqref{eq:H}, we have
\[
 J(it)=\exp\left(
 \frac{\ell}{2d}it(it+d)-\frac{\lambda}{d}it
 \right)H(it).
\]
It follows that there exist two positive constants
$C_1$ and $C_2$ such that
\[
 |J(it)|\leq C_1\exp\left(
 -\frac{\ell}{2d}t^2+C_2|t|
 \right)
 \qquad(t\in\R).
\]

Recall that
\[
 J(it)=\int_{\R}e^{itv}W(e^v)\dd v.
\]
By the Fourier inversion formula, we obtain
\[
 W(e^v)=\frac{1}{2\pi}
 \int_{\R}e^{-itv}J(it)\dd t
 \qquad(v\in\R).
\]

We now show that $W$ admits a holomorphic extension
to a neighborhood of $2\pi i$.
For $v\in\C$, let
\[
 L(v)=\frac{1}{2\pi}
 \int_{\R}e^{-itv}J(it)\dd t.
\]
Since
\[
 |e^{-itv}J(it)|
 \leq C_1\exp\left(
 -\frac{\ell}{2d}t^2+
 (C_2+|\Ima v|)|t|
 \right),
\]
the integral converges locally uniformly on $\C$.
Hence $L$ is entire.

For every positive real number $x$, we have
\[
 W(x)=L(\log x).
\]
By the identity theorem,
\[
 W(z)=L(\Log z)\qquad(\Rea z>0),
\]
where $\Log$ denotes the principal branch of the
logarithm. Since $L$ is entire, this equality gives
a holomorphic extension of $W$ to
$\C\setminus(-\infty,0]$.

The choice of $2\pi i$ is important. The logarithm is singular at
$0$, so the formula $L(\Log z)$ gives no extension there. At $2\pi i$
the principal logarithm is holomorphic, and periodicity gives
\[
 h(2\pi i+x)=h(x)\qquad(x>0).
\]
Thus the extension of $W$ is holomorphic at a point where we can
still use the decay in \eqref{eq:flat}.

Since $B$ is meromorphic on $\C$, there exists a
nonnegative integer $p$ such that
\[
 B(2\pi i+x)=O(x^{-p})
 \qquad(x\to 0^+).
\]
For every integer $N\geq 1$, it follows from
\eqref{eq:flat} that
\[
\begin{aligned}
 W(2\pi i+x)
 &=B(2\pi i+x)h(2\pi i+x)\\
 &=B(2\pi i+x)h(x)\\
 &=O(x^{-p})O_N(x^{N+p})\\
 &=O_N(x^N).
\end{aligned}
\]
Therefore, all the Taylor coefficients of $W$ at
$2\pi i$ vanish.
By the identity theorem, $W$ vanishes identically
on the right half-plane, a contradiction.
\end{proof}

We now use Hadamard's factorization theorem to relate
the zeros of $H$ to the preceding lemma.

\begin{prop}\label{prop:limitzero}
The function $J$ has infinitely many distinct nonreal
zeros in $0\leq\Rea s<d$. Their imaginary parts are
unbounded in absolute value.
\end{prop}

\begin{proof}
Suppose that $H$ has only finitely many zeros in $0\leq\Rea s<d$,
say $z_1,\ldots,z_r$ with multiplicities $m_1,\ldots,m_r$.
Each factor $e^{2\pi is/d}-e^{2\pi iz_j/d}$ has simple zeros
precisely at $z_j+kd$ for $k\in\Z$. Thus the trigonometric polynomial
\[
 D(s)=\prod_{j=1}^{r}
 \left(e^{2\pi is/d}-e^{2\pi iz_j/d}\right)^{m_j}
\]
has the same zeros as $H$, with the same multiplicities. Take $D=1$
if $r=0$.
Consequently, the function
\[
 E(s)=\frac{H(s)}{D(s)}
\]
extends to an entire function having no zeros.
Moreover, $E$ has period $d$.

We next show that $E$ has order at most two.
For $s=\sigma+it$, we have
\[
 \left|e^{2\pi is/d}\right|=e^{-2\pi t/d}.
\]
Thus $e^{2\pi is/d}$ tends to zero as $t\to+\infty$,
and its modulus tends to infinity as $t\to-\infty$,
uniformly in $\sigma$.
It follows that there exist constants $c_0>0$ and
$T>0$ such that
\[
 |D(\sigma+it)|\geq c_0
 \qquad(|t|\geq T).
\]
On the other hand, $E$ is continuous and periodic,
and hence bounded in $|\Ima s|\leq T$.
Together with \eqref{eq:Hbound}, this shows that
$E$ has order at most two.

Since $E$ is entire and has no zeros, Hadamard's
factorization theorem
\cite[Chap.~5, Thm.~5.1]{SS03}
gives
\[
 E(s)=e^{Q(s)},
\]
where $Q$ is a polynomial of degree at most two.

By the periodicity of $E$, we have
\[
 e^{Q(s+d)-Q(s)}=1.
\]
Hence
\[
 Q(s+d)-Q(s)\in 2\pi i\Z.
\]
Since $Q(s+d)-Q(s)$ is continuous, it must be constant.
Thus there exists an integer $k$ such that
\[
 Q(s+d)-Q(s)=2\pi ik.
\]
It follows that $Q$ has degree at most one and
\[
 Q(s)=\frac{2\pi ik}{d}s+C_0
\]
for some constant $C_0\in\C$.

Consequently,
\[
 H(s)=e^{C_0}e^{2\pi iks/d}D(s)
\]
is a trigonometric polynomial.
This contradicts Lemma~\ref{lem:nottrig}.

Therefore, $H$, and hence $J$, has infinitely many
distinct zeros in $0\leq\Rea s<d$.

Finally, since $J$ is entire and not identically zero,
it has only finitely many zeros in each compact rectangle
\[
 \{s\in\C:0\leq\Rea s\leq d,\ |\Ima s|\leq T\}.
\]
It follows that infinitely many of these zeros are
nonreal and that their imaginary parts are unbounded
in absolute value.
\end{proof}

\subsection{Zeros of the original series}\label{sub:lefttransfer}
\begin{proof}[Proof of Theorem~\ref{thm:mahler}]
Choose a nonreal zero $z_*$ of $J$ as in
Proposition~\ref{prop:limitzero}, and let $q$ be its multiplicity.
Choose $0<r<\min\{d/2,|\Ima z_*|\}$ so that $z_*$ is the only
zero of $J$ in $K=\{s:|s-z_*|\le r\}$. Write
\[
 J(s)=(s-z_*)^qV(s),\qquad m=\min_{s\in K}|V(s)|>0.
\]
By \eqref{eq:rate}, for all sufficiently large $n$,
\[
 |I_n(s)-J(s)|\le C_K b^{-n}<mr^q\le |J(s)|
 \qquad(s\in\partial K).
\]
By Rouch\'e's theorem, $I_n$ has exactly $q$ zeros in $K$, counted
with multiplicity. At any one of them, say $z_n$, we have
\[
 m|z_n-z_*|^q\le |J(z_n)|=|J(z_n)-I_n(z_n)|\le C_Kb^{-n}.
\]
By \eqref{eq:In}, $\rho_n=z_n-dn$ is a nonreal zero of $I$, hence
of $F_a$. This gives \eqref{eq:mahlerzeros}. The disks $K-dn$ are
pairwise disjoint since $2r<d$, and lie in $\Rea s<0$ for large $n$.
For real coefficients we can conjugate the zeros and $z_*$ if
necessary to obtain $\Ima z_*>0$.
\end{proof}

\begin{proof}[Proof of Theorem~\ref{thm:main}(ii) and the second part of
Corollary~\ref{cor:even}]
For even $b$ we have $t_b(bn+r)=(-1)^rt_b(n)$ for $0\le r<b$.
Thus $A_b(z)=\sum_{n\ge0}t_b(n)z^n$ satisfies
\[
 A_b(z)=R_b(z)A_b(z^b),\qquad
 R_b(z)=\sum_{r=0}^{b-1}(-1)^rz^r=\frac{1-z^b}{1+z}.
\]
The zero at $1$ is simple and
$\lim_{z\to1}R_b(z)/(1-z)=b/2$.
Apply Theorem~\ref{thm:mahler} with $d=1$. The choice $b=2$ gives
$R_2(z)=1-z$ and recovers \eqref{eq:F}.
\end{proof}

For $b=2$ we have $c=1$ and $u(x)=(e^x-1)/x$. The normalized
translates in \eqref{eq:In} are
\[
 2^{ns-n(n-1)/2}\Gamma(s-n)F(s-n),
\]
where the product is understood by continuation at the poles of
$\Gamma(s-n)$. In the notation of Berg and Kr\"uppel
\cite[Eq.~(1.2) and Prop.~9.3]{BK98}, with both of their parameters
equal to $2$,
\[
 \Phi(x)=e^{-x}B(x),\qquad
 G(x)=\Phi(x)\prod_{j\ge0}(1-e^{-2^jx})=W(x).
\]
A related periodic term occurs in de Bruijn's study of the reciprocal
product \cite{dB48}.

\begin{cor}\label{cor:heights}
For each even $b\ge2$ there are numbers $0<\tau_1<\tau_2<\cdots$ tending
to infinity such that, for every fixed $j$, $F_b$ has zeros
$\rho_{j,n}$ with
\[
 \Rea\rho_{j,n}\to-\infty,\qquad
 \Ima\rho_{j,n}\to \tau_j\qquad(n\to\infty).
\]
\end{cor}
\begin{proof}
Here $c=b/2>0$, and $W(x)$ is real for $x>0$. Thus
$J(\bar s)=\overline{J(s)}$. By Proposition~\ref{prop:limitzero}
we can choose zeros $z_j$ of $J$ with $0\le\Rea z_j<1$ and
$\tau_j=\Ima z_j$ strictly increasing to infinity. For each fixed $j$,
the proof of Theorem~\ref{thm:mahler} gives
$\rho_{j,n}=-n+z_j+O_j(b^{-n/q_j})$ for all sufficiently large $n$,
where $q_j$ is the multiplicity of $z_j$.
\end{proof}

\section*{Declaration of generative AI and AI-assisted technologies
in the manuscript preparation process}
The author used ChatGPT (OpenAI) to explore mathematical ideas,
develop and refine proofs, find relevant literature, and edit the
manuscript. The author reorganized the article and simplified the
proofs of several lemmas. For this revision, the author used
OpenAI Codex (GPT-6) to extend the prime correlation argument to
coefficients that may vanish, derive the even-base application,
and check the estimates for the limiting Mellin transform.
The author takes full responsibility for the content of the article.

\bibliographystyle{amsplain}
\bibliography{thue_morse_jnt}

@article{ADM22,
  author  = {Adamczewski, Boris and Drmota, Michael and M{\"u}llner, Clemens},
  title   = {{(Logarithmic)} densities for automatic sequences along primes and squares},
  journal = {Trans. Amer. Math. Soc.},
  volume  = {375},
  number  = {1},
  pages   = {455--499},
  year    = {2022},
  doi     = {10.1090/tran/8476}
}

@article{AC85,
  author  = {Allouche, Jean-Paul and Cohen, Henri},
  title   = {{Dirichlet} series and curious infinite products},
  journal = {Bull. London Math. Soc.},
  volume  = {17},
  number  = {6},
  pages   = {531--538},
  year    = {1985},
  doi     = {10.1112/blms/17.6.531}
}

@article{AL15,
  author  = {Allouche, Jean-Paul},
  title   = {{Thue}, combinatorics on words, and conjectures inspired by the {Thue--Morse} sequence},
  journal = {J. Th\'eor. Nombres Bordeaux},
  volume  = {27},
  number  = {2},
  pages   = {375--388},
  year    = {2015},
  doi     = {10.5802/jtnb.906}
}

@book{AS03,
  author    = {Allouche, Jean-Paul and Shallit, Jeffrey},
  title     = {Automatic Sequences: Theory, Applications, Generalizations},
  publisher = {Cambridge University Press},
  address   = {Cambridge},
  year      = {2003},
  doi       = {10.1017/CBO9780511546563}
}

@article{DT05,
  author  = {Dartyge, C{\'e}cile and Tenenbaum, G{\'e}rald},
  title   = {Sommes des chiffres de multiples d'entiers},
  journal = {Ann. Inst. Fourier (Grenoble)},
  volume  = {55},
  number  = {7},
  pages   = {2423--2474},
  year    = {2005},
  doi     = {10.5802/aif.2166}
}

@article{JT45,
  author  = {Jessen, B{\o}rge and Tornehave, Hans},
  title   = {Mean motions and zeros of almost periodic functions},
  journal = {Acta Math.},
  volume  = {77},
  pages   = {137--279},
  year    = {1945},
  doi     = {10.1007/BF02392225}
}

@article{TO22,
  author  = {T{\'o}th, L{\'a}szl{\'o}},
  title   = {Linear combinations of {Dirichlet} series associated with the {Thue--Morse} sequence},
  journal = {Integers},
  volume  = {22},
  pages   = {A98},
  year    = {2022}
}

@article{AMP00,
  author  = {Allouche, Jean-Paul and {Mend\`es France}, Michel
             and Peyri\`ere, Jacques},
  title   = {Automatic {Dirichlet} series},
  journal = {J. Number Theory},
  volume  = {81},
  number  = {2},
  pages   = {359--373},
  year    = {2000},
  doi     = {10.1006/jnth.1999.2487}
}

@article{BK98,
  author  = {Berg, Lothar and Kr{\"u}ppel, Manfred},
  title   = {On the solution of an integral-functional equation
             with a parameter},
  journal = {Z. Anal. Anwend.},
  volume  = {17},
  number  = {1},
  pages   = {159--181},
  year    = {1998},
  doi     = {10.4171/ZAA/814}
}

@article{dB48,
  author  = {de Bruijn, N. G.},
  title   = {On {Mahler}'s partition problem},
  journal = {Indag. Math.},
  volume  = {10},
  pages   = {210--220},
  year    = {1948}
}

@book{SS03,
  author    = {Stein, Elias M. and Shakarchi, Rami},
  title     = {Complex Analysis},
  series    = {Princeton Lectures in Analysis},
  volume    = {2},
  publisher = {Princeton University Press},
  address   = {Princeton, NJ},
  year      = {2003}
}

@article{GR93,
  author = {Grabner, Peter J.},
  title = {Completely {$q$}-multiplicative functions: the {Mellin} transform approach},
  journal = {Acta Arith.},
  year = {1993},
  volume = {65},
  number = {1},
  pages = {85--96},
  doi = {10.4064/aa-65-1-85-96}
}

@article{CO20,
  author = {Coons, Michael},
  title = {Degree-one {Mahler} functions: asymptotics, applications and speculations},
  journal = {Bull. Aust. Math. Soc.},
  volume = {102},
  number = {3},
  pages = {399--409},
  year = {2020},
  doi = {10.1017/S0004972720000040}
}

@article{PR24,
  author = {Poulet, Marina and Rivoal, Tanguy},
  title = {Radial behavior of {Mahler} functions},
  journal = {Int. J. Number Theory},
  volume = {20},
  number = {9},
  pages = {2187--2226},
  year = {2024},
  doi = {10.1142/S1793042124501070}
}

@article{SW09,
  author = {Saias, Eric and Weingartner, Andreas},
  title = {Zeros of {Dirichlet} series with periodic coefficients},
  journal = {Acta Arith.},
  year = {2009},
  volume = {140},
  number = {4},
  pages = {335--344},
  doi = {10.4064/aa140-4-4}
}

@article{GL14,
  author = {Gl{\"o}ckner, Helge and Lucht, Lutz G.},
  title = {Weighted inversion of general {Dirichlet} series},
  journal = {Trans. Amer. Math. Soc.},
  year = {2014},
  volume = {366},
  number = {6},
  pages = {3275--3293},
  doi = {10.1090/S0002-9947-2013-06018-7}
}

@article{PR23,
  author = {Pa{\'n}kowski, {\L}ukasz and Righetti, Mattia},
  title = {Zeros of {$L(s)+L(2s)+\cdots+L(Ns)$} in the region of absolute convergence},
  journal = {J. Number Theory},
  year = {2023},
  volume = {242},
  pages = {647--659},
  doi = {10.1016/j.jnt.2022.05.005}
}

@article{FGD95,
  author = {Flajolet, Philippe and Gourdon, Xavier and Dumas, Philippe},
  title = {{Mellin} transforms and asymptotics: Harmonic sums},
  journal = {Theoret. Comput. Sci.},
  year = {1995},
  volume = {144},
  number = {1--2},
  pages = {3--58},
  doi = {10.1016/0304-3975(95)00002-E}
}
\end{document}